\documentclass[11pt,a4paper]{amsart}
\usepackage[utf8]{inputenc}
\usepackage[T1]{fontenc}
\usepackage{lmodern}
\usepackage{amsmath,amssymb,amsthm,mathtools}
\usepackage[margin=2.65cm]{geometry}
\usepackage{tikz}
\definecolor{ink}{RGB}{26,60,78}
\definecolor{sea}{RGB}{18,118,121}
\definecolor{rust}{RGB}{175,72,33}
\usepackage[colorlinks=true,linkcolor=ink,citecolor=sea,urlcolor=sea]{hyperref}
\newtheorem{theorem}{Theorem}[section]
\newtheorem{lemma}[theorem]{Lemma}
\newtheorem{proposition}[theorem]{Proposition}

\theoremstyle{definition}

\theoremstyle{remark}
\newtheorem{remark}[theorem]{Remark}
\numberwithin{equation}{section}
\newcommand{\R}{\mathbb R}
\newcommand{\Rn}{\mathbb R^n}
\newcommand{\Om}{\Omega}
\newcommand{\pOm}{\partial\Omega}
\newcommand{\K}{\mathcal K}
\newcommand{\Pol}{G}
\newcommand{\Pg}{\mathcal P}
\newcommand{\Haus}{\mathcal H^{n-1}}
\newcommand{\dx}{\,dx}
\newcommand{\dH}{\,d\mathcal H^{n-1}}
\newcommand{\eps}{\varepsilon}

\DeclareMathOperator{\diam}{diam}
\DeclareMathOperator{\dist}{dist}
\DeclareMathOperator{\diver}{div}

\allowdisplaybreaks[1]
\title[Quantitative inequalities for two torsion functionals]{Quantitative inequalities for the mean-to-max ratio
of the torsion function and for the P\'olya functional}
\author[V. Amato]{Vincenzo Amato}
\address[V. Amato]{Mathematical and Physical Sciences for Advanced Materials and Technologies,
Scuola Superiore Meridionale, Largo San Marcellino 10, 80138 Napoli, Italy.}
\email{v.amato@ssmeridionale.it}
\author[F. Della Pietra]{Francesco Della Pietra}
\address[F. Della Pietra]{Dipartimento di Matematica e Applicazioni ``R. Caccioppoli'',
Universit\`a degli Studi di Napoli Federico II, Via Cintia, Complesso Universitario Monte S. Angelo, 80126 Napoli, Italy.}
\email{f.dellapietra@unina.it}
\author[N. Gavitone]{Nunzia Gavitone}
\address[N. Gavitone]{Dipartimento di Matematica e Applicazioni ``R. Caccioppoli'',
Universit\`a degli Studi di Napoli Federico II, Via Cintia, Complesso Universitario Monte S. Angelo, 80126 Napoli, Italy.}
\email{nunzia.gavitone@unina.it}
\author[R. Sannipoli]{Rossano Sannipoli}
\address[R. Sannipoli]{Department of Mathematics, Faculty of Nuclear Sciences and Physical Engineering,
Czech Technical University in Prague, Trojanova 13, 120 00, Prague, Czech Republic.}
\email{rossano.sannipoli@fjfi.cvut.cz}
\date{Working draft, December 23, 2026}
\begin{document}
\begin{abstract}
We prove quantitative versions of the sharp lower bounds for the mean-to-max
ratio of the torsion function and for the P\'olya functional on bounded convex
sets. The remainder terms are powers of two geometric quantities, which measure
the thickness of the set and its distance from the class of tangential bodies.
The exponents are optimal. As a consequence, the convex sets for which either
functional is close to its infimum are thin and close to tangential bodies.
\end{abstract}
\maketitle

\section{Introduction}
Let $\K_n$ be the class of non-empty, bounded, open and convex sets of $\Rn$, $n\ge2$.
For $\Om\in\K_n$ we denote by $u_\Om$ the torsion function of $\Om$, that is, the
solution to
\[
 \begin{cases}
 -\Delta u=1&\text{in }\Om,\\
 u=0&\text{on }\pOm,
 \end{cases}
\]
and we set
\[
 T(\Om)=\int_\Om u_\Om\dx,\qquad M(\Om)=\max_{\overline\Om}u_\Om .
\]
This paper deals with the following two scaling invariant functionals:
\[
 F(\Om)=\frac{T(\Om)}{M(\Om)|\Om|},\qquad
 \Pol(\Om)=\frac{\lambda_1(\Om)T(\Om)}{|\Om|},
\]
where $\lambda_1(\Om)$ denotes the first Dirichlet eigenvalue of the Laplacian.
The first one is the mean-to-max ratio of the torsion function, also called its
efficiency, while the second one is usually referred to as the P\'olya functional.

The study of the ratio between the mean and the maximum of a positive solution to
an elliptic problem goes back to Payne and Stakgold \cite{PS73}. In the case of
the torsion function we refer, for instance, to \cite{HLP18,vdBBK21,BB23}.
In \cite{HLP18} the authors proved that
\[
 \frac1{(n+1)^2}\le F(\Om)\le\frac23,
\]
where the upper bound is sharp along a sequence of thinning parallelepipeds.
The lower bound was improved to $2/(n(n+2))$ in \cite{DGG18}. In dimension two,
it was conjectured in \cite[Section 2.4]{HLP18} that the infimum is $1/3$ and
that a minimizing sequence is given by isosceles triangles collapsing onto their base.

As far as $\Pol$ is concerned, the classical inequality of P\'olya gives
$\Pol(\Om)\le1$ on open sets of finite measure, see \cite{PSz51,Polya60,vdBFNT16}.
In the class of convex sets, van den Berg, Buttazzo and Pratelli conjectured that
the infimum and the supremum are, respectively, $\pi^2/(2(n+1)(n+2))$ and
$\pi^2/12$, see \cite[Conjecture 4.2]{vdBBP21}. We refer also to
\cite{vdBFNT20,BM24} for the study of particular classes of convex sets, and to
\cite{DG14,DdBG20,DP20,PPT20,BMS26} for related bounds on the first eigenvalue
and on the torsional rigidity. Other functionals involving these quantities are
studied in \cite{ANTV26,vdBG24}, while the efficiency of the first Dirichlet
eigenfunction is considered in \cite{vdBDDG21,DP26}.
The two minimization problems are related by Payne's inequality
\cite{Payne81}, namely
\begin{equation}\label{eq:relation}
 \Pol(\Om)=\lambda_1(\Om)M(\Om)F(\Om)\ge\frac{\pi^2}8 F(\Om).
\end{equation}

The starting point of our work is given by the sharp lower bounds
\begin{equation}\label{eq:sharp}
 F(\Om)>f_n:=\frac4{(n+1)(n+2)},\qquad
 \Pol(\Om)>g_n:=\frac{\pi^2}{2(n+1)(n+2)}.
\end{equation}
In the plane, the inequality for $F$ was obtained by Deng in \cite{Deng26}.
In Section~\ref{sec:base} we prove \eqref{eq:sharp} in any dimension.
Simultaneously and independently of our work, the same inequalities have been
proved by Zhang and Zhou in \cite{ZZ26}, together with the sharp upper bound for
$\Pol$. Incidentally, let us mention that they are also stated in the
preprint \cite{Deng26b}. The inequality of Lemma~\ref{lem:wP} is common to
our proof and to the one in \cite{ZZ26}, see \cite[(2.7)]{ZZ26}, while the
integral estimates are different. We give the proof in detail, since it leaves
two remainder terms, which are the starting point of the quantitative analysis.

The infima $f_n$ and $g_n$ are approached by cones of fixed base and vanishing
height, and they are not attained. It is then natural to ask what the convex
sets for which $F$ or $\Pol$ is close to its infimum look like. Questions of
this kind have been studied for the P\'olya and Makai inequalities for the
torsional rigidity in \cite{AGS25,AGS26}, see also \cite{AMPS23,PP26}, and for
the Neumann and Steklov eigenvalues of collapsing domains in \cite{ACC25}.

Following \cite{AGS25,AGS26}, we consider the quantities
\begin{equation}\label{eq:ag}
 \alpha(\Om)=\frac{w_\Om}{\diam(\Om)},\qquad
 \gamma(\Om)=n-\frac{P(\Om)R_\Om}{|\Om|},
\end{equation}
where $w_\Om$, $R_\Om$ and $P(\Om)$ are the minimal width, the inradius and the
perimeter of $\Om$, respectively. We recall that $0\le\gamma(\Om)<n-1$ and that
$\gamma$ vanishes on tangential bodies, i.e., on convex sets whose inner parallel
sets are homothetic to the set itself, see \cite{AGS26}. In the terminology of
\cite{AGS26}, a sequence for which $\alpha$ goes to zero is a sequence of
thinning domains. In dimension $n\ge3$ it is convenient to measure the thickness
of $\Om$ also by means of
\[
 \alpha_2(\Om)=\frac{w_\Om}{d_2(\Om)},\qquad
 d_2(\Om)=\min_{\dim V=2}\diam(\pi_V\Om),
\]
where $\pi_V$ denotes the orthogonal projection onto the linear subspace $V$.
Clearly $\alpha\le\alpha_2\le1$, and $\alpha=\alpha_2$ in dimension two.

Our main results are contained in the following theorems.

\begin{theorem}\label{thm:quant}
Let $n\ge2$ and let $\Om\in\K_n$. Then,
\begin{equation}\label{eq:quant}
 F(\Om)-f_n\ge A_n\gamma(\Om)^2+B_n\alpha_2(\Om)
 \ge A_n\gamma(\Om)^2+B_n\alpha(\Om),
\end{equation}
where
\[
 A_n=\frac4{\pi n(n+1)(n+2)(4n^2-n-2)},\qquad
 B_n=\frac{f_n}{2272(n+2)^2(n+1)\sqrt n}.
\]
Moreover, both exponents are optimal.
\end{theorem}

By \eqref{eq:relation}, inequality \eqref{eq:quant} gives a lower bound for
$\Pol(\Om)-g_n$ with the same exponents. For the P\'olya functional, however, the
optimal power of the thickness is smaller.

\begin{theorem}\label{thm:spectral}
Let $n\ge2$. There exists a positive constant $c$ depending only on $n$ such that,
for every $\Om\in\K_n$,
\begin{equation}\label{eq:spectral}
 \Pol(\Om)-g_n\ge c\left(\gamma(\Om)^2+\alpha_2(\Om)^{2/3}\right)
 \ge c\left(\gamma(\Om)^2+\alpha(\Om)^{2/3}\right).
\end{equation}
Moreover, both exponents are optimal.
\end{theorem}

Here optimality means that neither exponent can be replaced by a smaller positive
one, even dropping the other term. The optimality is obtained along thin cones,
and along thin cones to which a thin cylinder is added, see
Section~\ref{sec:sharp}. Theorems~\ref{thm:quant} and \ref{thm:spectral} state
that the convex sets for which $F$ or $\Pol$ is close to its infimum are thin
and close to tangential bodies. Let us observe that neither condition can be
dropped: $\gamma$ vanishes on balls, while along thinning parallelepipeds
$\alpha_2$ goes to zero and $F$ tends to its supremum.

Let us briefly comment on the proofs. The proof of \eqref{eq:sharp} relies on
the concavity of $\sqrt{u_\Om}$ and on the classical bound for the function
$|\nabla u_\Om|^2+2u_\Om$. They give a pointwise inequality, which we integrate
by means of the divergence theorem applied to two suitable vector fields.
The remainder in the pointwise inequality is then estimated in two ways. Near the
boundary of $\Om$ it controls $\gamma$, while near the maximum point of $u_\Om$
it controls $\alpha_2$. The different power in \eqref{eq:spectral} is due to
the first eigenfunction, which has to concentrate where the sections of $\Om$
are long.

The paper is organized as follows. In Section~\ref{sec:prelim} we introduce the
notation and recall some properties of the torsion function. Section~\ref{sec:base}
is devoted to the proof of \eqref{eq:sharp}. In Section~\ref{sec:quant} we prove
inequality \eqref{eq:quant}, and in Section~\ref{sec:spectral} inequality
\eqref{eq:spectral}. Finally, in Section~\ref{sec:sharp} we discuss the
optimality of the exponents.

\section{Notation and preliminary results}\label{sec:prelim}

\subsection{Some properties of convex sets}
Throughout this article, $|\cdot|$ will denote the Euclidean norm or the Lebesgue
measure in the appropriate dimension, and $\mathcal H^{n-1}$ the
$(n-1)$-dimensional Hausdorff measure. We denote by $B_r(x)$ the open ball
centered at $x$ of radius $r$ and by $B_r$ the ball centered at the origin.
Let $\Om\in\K_n$. As in \cite{AGS26}, we denote by
$h_\Om(y)=\sup_{x\in\Om}x\cdot y$ its support function. The width of $\Om$ in
the direction of a unit vector $y$ is the distance between the two supporting
hyperplanes of $\Om$ orthogonal to $y$, and the minimal width of $\Om$ is
\[
 w_\Om=\min_{y\in\mathbb S^{n-1}}\big(h_\Om(y)+h_\Om(-y)\big).
\]
Moreover, $P(\Om)=\Haus(\pOm)$ and $R_\Om$ is the radius of a largest ball contained in $\Om$.
We recall some elementary estimates, valid also in dimension one with the convention that
the perimeter of an interval is two:
\begin{equation}\label{eq:geometry}
 2R_\Om\le w_\Om\le(n+1)R_\Om,\qquad
 R_\Om P(\Om)\le n|\Om|.
\end{equation}
With an incenter at the origin, the last inequality follows by integrating
$x\cdot\nu\ge R_\Om$ on $\pOm$, where $\nu$ is the outer unit normal.
For the second one we recall that the origin belongs to the convex hull of the directions
$y$ such that $h_\Om(y)=R_\Om$. Otherwise, by strict separation and compactness,
one could move the center of the ball and increase its radius. By Carath\'eodory's theorem,
we can write $0=\sum_{i=1}^k a_i y_i$, with $k\le n+1$, $a_i>0$, $\sum_i a_i=1$.
If $a_1=\max_i a_i$, then $h_\Om(-y_1)\le (1-a_1)R_\Om/a_1$, as desired.

We denote by $\Om_t$ the inner parallel set $\{x\in\Om:\dist(x,\pOm)>t\}$.
If the origin is an incenter and $0<t<R_\Om$, the inclusion
$(1-t/R_\Om)\Om\subseteq\Om_t$ and the monotonicity of the perimeter of convex
sets give
\begin{equation}\label{eq:inner}
 P(\Om_t)\ge (1-t/R_\Om)^{n-1}P(\Om),
\end{equation}
see \cite{Sch14,AGS26}.

\begin{figure}[htbp]
\centering
\begin{tikzpicture}[font=\small,line join=round,>=stealth]
\begin{scope}[shift={(-3.3,0)}]
 \coordinate (O) at (0,1.22); \coordinate (A) at (3.4,.86);
 \coordinate (B) at (-1.6,-.18); \coordinate (C) at (0,1.91);
 \filldraw[fill=sea!16,draw=sea,thick] (B)--(C)--(A)--cycle;
 \draw[densely dashed,ink] (B)--(O)--(A) (O)--(C);
 \node[above right,ink] at (C) {$\eps e_3$};
 \node[right,ink] at (A) {$e_1$}; \node[left,ink] at (B) {$e_2$};
 \node[below right,ink] at (O) {$0$};
 \node at (.76,-.77) {$\alpha_2\longrightarrow0$};
\end{scope}
\begin{scope}[shift={(3.05,0)}]
 \coordinate (O) at (0,.81); \coordinate (A) at (4.11,.38);
 \coordinate (B) at (-.73,.11); \coordinate (C) at (0,1.66);
 \filldraw[fill=rust!14,draw=rust,thick] (B)--(C)--(A)--cycle;
 \draw[densely dashed,ink] (B)--(O)--(A) (O)--(C);
 \node[above,ink] at (C) {$\eps e_3$};
 \node[right,ink] at (A) {$e_1$}; \node[left,ink] at (B) {$\eps e_2$};
 \node[below right,ink] at (O) {$0$};
 \node at (1.43,-.77) {$\inf_\eps\alpha_2>0$};
\end{scope}
\end{tikzpicture}
\caption{Two families of simplices with $\gamma=0$ and $\alpha\to0$ as $\eps\to0^+$.
On the left one height tends to zero, while on the right the whole face
opposite to $e_1$ shrinks to a point.}
\label{fig:tetra}
\end{figure}
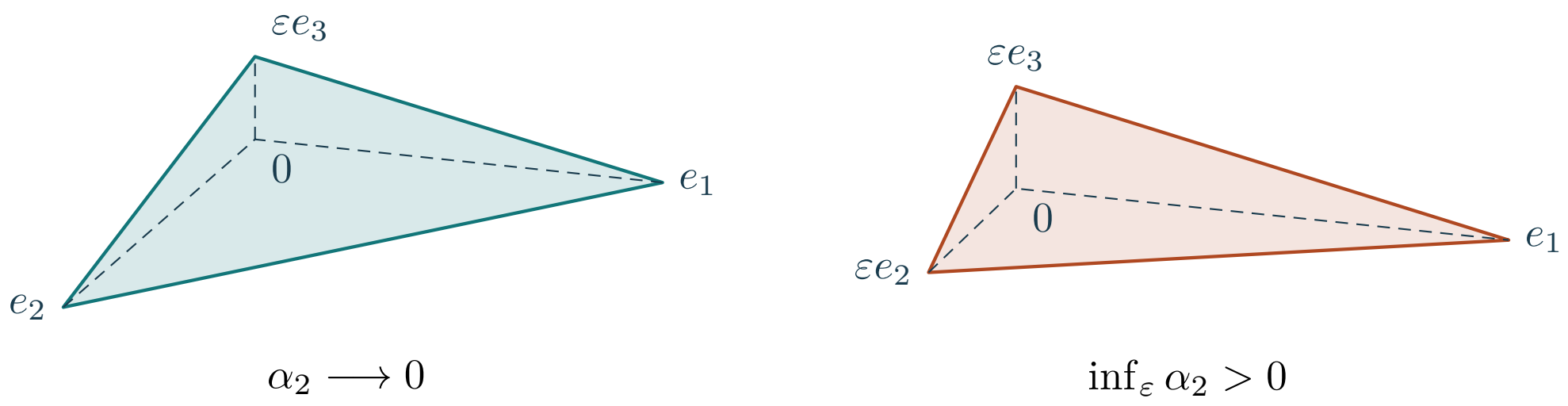

In the definition of $d_2$ the minimum is attained, and $\diam(\pi_V\Om)$ is the
largest width of $\Om$ in the directions of $V$. Let us give an example of
the difference between $\alpha$ and $\alpha_2$. Consider in dimension three the
two tetrahedra in Figure~\ref{fig:tetra}, having the origin and three points on
the positive coordinate axes as vertices. Every simplex is a tangential body, so
that $\gamma=0$, and in both cases $\alpha$ goes to zero. Any plane intersects
the plane of the fixed triangular face of the first tetrahedron in at least one
direction, along which the width is bounded from below. Hence $\alpha_2\to0$.
For the second tetrahedron the projection orthogonal to the fixed edge is a
triangle of diameter $\sqrt2\,\eps$, whereas the tetrahedron contains a copy of
the unit coordinate simplex scaled by $\eps$. It follows that $\alpha_2$ is
bounded away from zero, and by Theorem~\ref{thm:quant} the same holds for
$F-f_n$.

\subsection{The torsion function}
Let $\Om\in\K_n$ and $u=u_\Om$. We recall that $u$ is positive and smooth in
$\Om$ and continuous on $\overline\Om$, and that
\begin{equation}\label{eq:var}
 T(\Om)=\max_{\psi\in H^1_0(\Om)}
 \int_\Om(2\psi-|\nabla\psi|^2)\dx,\qquad
 \lambda_1(\Om)=\min_{\substack{\psi\in H^1_0(\Om)\\\psi\ne0}}
 \frac{\int_\Om|\nabla\psi|^2\dx}{\int_\Om\psi^2\dx}.
\end{equation}
Moreover, since $\diver(u\,x)=nu+x\cdot\nabla u$ and $u$ vanishes on $\pOm$, we have
\begin{equation}\label{eq:pohozaev}
 \int_\Om x\cdot\nabla u\dx=-n\int_\Om u\dx .
\end{equation}
The torsion function of $x_0+r\Om$ is $r^2u((x-x_0)/r)$. Hence, up to a
translation and a dilation, in this section and in the next two ones we assume that
\begin{equation}\label{eq:normal}
 u(0)=M(\Om)=\frac12,\qquad\text{so that}\qquad
 F(\Om)=\frac2{|\Om|}\int_\Om u\dx .
\end{equation}
Under \eqref{eq:normal} we consider the functions
\[
 v=\sqrt{2u},\qquad \Pg=|\nabla u|^2+2u,\qquad w=2u-x\cdot\nabla u .
\]
The function $\Pg$ is the so-called $P$-function of the torsion problem.
We shall use two classical properties of the torsion function of a convex set.
The first one is the concavity of its square root, see \cite{ML71,Ken85} and
also \cite{HNST18}. The second one is the bound for the function $\Pg$ proved in
\cite{Payne68,PP77}, which holds on every convex set by \cite{PS10}.

\begin{lemma}\label{lem:concave}
Let $\Om\in\K_n$ be such that $M(\Om)=u(0)=1/2$. Then, $v$ is concave in $\Om$ and
$\Pg\le1$ in $\Om$.
\end{lemma}

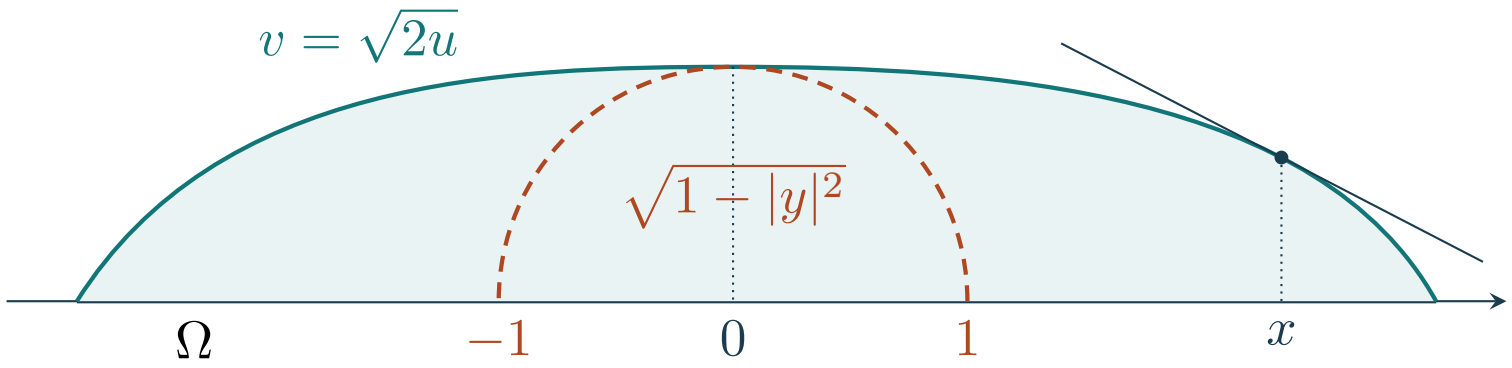
\begin{figure}[htbp]
\centering
\begin{tikzpicture}[x=1.55cm,y=1.55cm,>=stealth,font=\small,line join=round]
 \draw[->,ink] (-3.1,0)--(3.3,0);
 \draw[ink,thick] (-2.8,0)--(3,0);
 \draw[sea,thick,fill=sea!9] (-2.8,0) .. controls (-2.2,.95) and (-1,1) .. (0,1)
      .. controls (1.1,1) and (2.5,.9) .. (3,0);
 \draw[rust,thick,densely dashed] (1,0) arc (0:180:1);
 \draw[ink] (1.4,1.10)--(3.2,.168);
 \fill[ink] (2.34,.613) circle(1.3pt);
 \draw[densely dotted,ink] (2.34,.613)--(2.34,0) node[below] {$x$};
 \draw[densely dotted,ink] (0,1)--(0,0) node[below] {$0$};
 \node[below,rust] at (-1,0) {$-1$}; \node[below,rust] at (1,0) {$1$};
 \node[sea,above] at (-1.6,.93) {$v=\sqrt{2u}$};
 \node[rust] at (0,.45) {$\sqrt{1-|y|^2}$};
 \node[below] at (-2.3,0) {$\Omega$};
\end{tikzpicture}
\caption{The graph of $v$ lies above the unit half sphere and below each of its
tangent planes. Comparing the tangent plane at $x$ with the half sphere gives
\eqref{eq:wP}.}
\label{fig:tangent}
\end{figure}

Let us collect some consequences of Lemma~\ref{lem:concave}. Every critical
point of $v$ is a maximum point, so that $\nabla u\ne0$ where $u<1/2$. For
$0<s<1$ we denote by
\[
 U_s=\{x\in\Om:\ v(x)>s\}
\]
the superlevel sets of $v$. They are convex sets with smooth boundary, and their
closure is contained in $\Om$. Since $v(0)=1$, the concavity of $v$ gives
$v((1-s)x)\ge s+(1-s)v(x)>s$ for every $x\in\Om$, that is,
\begin{equation}\label{eq:Us}
 (1-s)\Om\subseteq U_s\subseteq\Om .
\end{equation}
Where $\nabla u\ne0$ we put $\nu=-\nabla u/|\nabla u|$, which on $\partial U_s$
is the outer unit normal. By the concavity of $v$ we have
$u_{\tau\tau}\le0$ for every direction $\tau$ orthogonal to $\nu$. Since
$\Delta u=-1$, we get
\begin{equation}\label{eq:unn}
 u_{\nu\nu}\ge-1 .
\end{equation}
Finally, let us extend $u$ by zero outside $\Om$. The inequality $\Pg\le1$
implies that the function $\sqrt{1-2u}$ is $1$-Lipschitz in $\Rn$. Since it
vanishes at the origin, we have
\begin{equation}\label{eq:lip}
 \sqrt{1-2u(y)}\le|y|\qquad\text{for every }y\in\Rn,
\end{equation}
that is,
\begin{equation}\label{eq:ball}
 B_1\subseteq\Om\qquad\text{and}\qquad v(y)\ge\sqrt{1-|y|^2}\quad\text{for every }y\in B_1 .
\end{equation}
In particular $R_\Om\ge1$. The next lemma is the pointwise inequality on which
the whole paper is based, see Figure~\ref{fig:tangent}.

\begin{lemma}\label{lem:wP}
Let $\Om\in\K_n$ be such that $M(\Om)=u(0)=1/2$. Then,
\begin{equation}\label{eq:support}
 w(x)\ge v(x)v(y)-y\cdot\nabla u(x)\qquad\text{for every }x,y\in\Om .
\end{equation}
In particular,
\begin{equation}\label{eq:wP}
 w\ge\sqrt{\Pg}\qquad\text{in }\Om .
\end{equation}
\end{lemma}
\begin{proof}
Since $v$ is concave, we have $v(y)\le v(x)+\nabla v(x)\cdot(y-x)$. Multiplying
by $v(x)$ and recalling that $v\nabla v=\nabla u$, we get \eqref{eq:support}.
Let us choose $y=-\nabla u(x)/\sqrt{\Pg(x)}$, which belongs to $B_1$. By
\eqref{eq:ball} we have $v(y)\ge v(x)/\sqrt{\Pg(x)}$, and \eqref{eq:support} gives
\[
 w(x)\ge\frac{v(x)^2+|\nabla u(x)|^2}{\sqrt{\Pg(x)}}=\sqrt{\Pg(x)} ,
\]
which concludes the proof.
\end{proof}

We conclude this section by recalling Payne's inequality, see \cite{Payne81}.

\begin{lemma}\label{lem:payne}
Let $\Om\in\K_n$. Then, $\lambda_1(\Om)M(\Om)\ge\pi^2/8$.
\end{lemma}

\section{Proof of the sharp lower bounds}\label{sec:base}

Throughout this section $\Om\in\K_n$ is normalized as in \eqref{eq:normal},
that is, $M(\Om)=u(0)=1/2$. We consider
the function $\theta:\Om\to[0,\pi/2)$ defined by
\begin{equation}\label{eq:theta}
 \theta(x)=\arctan\frac{|\nabla u(x)|}{v(x)} .
\end{equation}
It vanishes at the maximum points of $u$, and it is close to $\pi/2$ near the
points of $\pOm$ where the gradient of $u$ does not vanish. Since $v^2=2u$, we have
\begin{equation}\label{eq:cos}
 \frac1{\cos^2\theta}=1+\tan^2\theta=\frac{v^2+|\nabla u|^2}{v^2}=\frac{\Pg}{v^2},
 \qquad\text{that is,}\qquad
 \frac1{\cos\theta}=\frac{\sqrt{\Pg}}{v}\qquad\text{in }\Om .
\end{equation}
Since $|\nabla u|/v=|\nabla v|$, at every point $\theta$ is the slope of the graph of
$v$. The proof is based on two vector fields of the form $\varphi(\theta)\nabla u$ and
$v\,\varphi(\theta)\nabla u$, where $\varphi$ is an even and real analytic function in
$(-\pi/2,\pi/2)$. Then $\varphi(\theta)$ is an analytic function of
$\tan^2\theta=|\nabla u|^2/(2u)$, so that these vector fields are smooth in $\Om$.
Let us compute their divergence where $\nabla u\ne0$. Let $q=\tan\theta$.
Differentiating $q^2=|\nabla u|^2/(2u)$ in the direction of $\nabla u$ and using
\eqref{eq:unn}, we obtain
\[
 \nabla q\cdot\nabla u=q\,u_{\nu\nu}-q^3\ge-q\left(1+q^2\right),
 \qquad\text{hence}\qquad
 \nabla\theta\cdot\nabla u=\frac{\nabla q\cdot\nabla u}{1+q^2}\ge-\tan\theta .
\]
Let $j\in\{0,1\}$ and let $\varphi'\le0$ in $[0,\pi/2)$. Since $\Delta u=-1$ and
$\nabla v\cdot\nabla u=v\tan^2\theta$, we have
\begin{equation}\label{eq:divgen}
\begin{split}
 \diver\left(v^jg(\theta)\nabla u\right)
 &=v^j\left[\left(j\tan^2\theta-1\right)\varphi(\theta)+\varphi'(\theta)\,\nabla\theta\cdot\nabla u\right]\\
 &\le-v^j\left[\tan\theta\,\varphi'(\theta)+\left(1-j\tan^2\theta\right)\varphi(\theta)\right].
\end{split}
\end{equation}
Since $\{\nabla u\ne0\}$ is dense in $\Om$, the inequality between the first
and the last term of \eqref{eq:divgen} holds in $\Om$ by continuity. In the next
two lemmas we choose $\varphi$ in such a way that the quantity in square brackets is a
constant minus $1/\cos\theta$, and we integrate on the sets $U_s$. We recall that
on $\partial U_s$ we have $v=s$ and $|\nabla u|=s\tan\theta$, and that
$P(U_s)\le P(\Om)$ by the monotonicity of the perimeter of convex sets.

\begin{lemma}\label{lem:int1}
Let $\Om\in\K_n$ be such that $M(\Om)=u(0)=1/2$. Then,
\begin{equation}\label{eq:int1}
 (n+1)\int_\Om v\dx=\int_\Om\frac wv\dx\ge\frac\pi2|\Om|+\int_\Om\frac{w-\sqrt{\Pg}}{v}\dx .
\end{equation}
\end{lemma}
\begin{proof}
For $\theta\in(-\pi/2,\pi/2)$ let
\[
 \varphi_1(\theta)=\frac\pi2-\frac{\theta}{\sin\theta},
\]
where $\theta/\sin\theta$ is equal to $1$ at $\theta=0$. This function is even
and real analytic. Since
$\varphi_1'(\theta)=-(\sin\theta-\theta\cos\theta)/\sin^2\theta$ and
$\tan\theta\ge\theta$ in $[0,\pi/2)$, we have $\varphi_1'\le0$ there, and
\begin{equation}\label{eq:g1}
 \tan\theta\,\varphi_1'(\theta)+\varphi_1(\theta)=\frac\pi2-\frac1{\cos\theta} .
\end{equation}
Moreover, $\tan\theta\,\varphi_1(\theta)$ is bounded in $[0,\pi/2)$ by a constant
$\kappa$: indeed, setting $\eta=\pi/2-\theta$, we have
$\varphi_1(\theta)=\eta+O(\eta^2)$ and $\tan\theta\le1/\eta$.

By \eqref{eq:divgen} with $j=0$, \eqref{eq:g1} and \eqref{eq:cos}, we get
\[
 \diver\big(\varphi_1(\theta)\nabla u\big)\le\frac{\sqrt{\Pg}}{v}-\frac\pi2
 \qquad\text{in }\Om .
\]
Let us integrate this inequality on $U_s$. On $\partial U_s$ we have
$|\varphi_1(\theta)\nabla u|\le\kappa s$, so that the divergence theorem gives
\begin{equation}\label{eq:level1}
 \int_{U_s}\frac{\sqrt{\Pg}}{v}\dx\ge\frac\pi2|U_s|-\kappa s\,P(\Om).
\end{equation}
On the other hand, $w/v=v-x\cdot\nabla v$ and $\diver(v\,x)=nv+x\cdot\nabla v$.
Since $v=s$ on $\partial U_s$, we have
\[
 \int_{U_s}\frac wv\dx=(n+1)\int_{U_s}v\dx-ns|U_s| .
\]
The integrands are positive by \eqref{eq:wP}. Letting $s\to0^+$, we obtain the
equality in \eqref{eq:int1}, and the inequality follows from \eqref{eq:level1}.
\end{proof}

\begin{lemma}\label{lem:int2}
Let $\Om\in\K_n$ be such that $M(\Om)=u(0)=1/2$. Then,
\begin{equation}\label{eq:int2}
 \int_\Om\sqrt{\Pg}\dx\ge\frac4\pi\int_\Om v\dx .
\end{equation}
\end{lemma}
\begin{proof}
For $\theta\in(-\pi/2,\pi/2)$ let
\[
 \varphi_2(\theta)=\frac2\pi\left(1+\frac{2\theta}{\sin2\theta}\right)-\frac1{\cos\theta},
\]
where $2\theta/\sin2\theta$ is equal to $1$ at $\theta=0$. This function is even
and real analytic. We claim that
\begin{equation}\label{eq:g2}
 \tan\theta\,\varphi_2'(\theta)+\left(1-\tan^2\theta\right)\varphi_2(\theta)=\frac4\pi-\frac1{\cos\theta} .
\end{equation}
Let $\ell(\theta)=2\theta/\sin2\theta$. A straightforward computation shows that
\[
 \tan\theta\,\ell'(\theta)=\frac{\sin\theta\cos\theta-\theta\cos2\theta}{\sin\theta\cos^3\theta},
 \qquad
 \left(1-\tan^2\theta\right)\big(1+\ell(\theta)\big)
 =\frac{\cos2\theta}{\cos^2\theta}\left(1+\frac{\theta}{\sin\theta\cos\theta}\right).
\]
The terms containing $\theta$ cancel out, and the sum of the two expressions is
$(1+\cos2\theta)/\cos^2\theta=2$. In the same way, the left-hand side of
\eqref{eq:g2}, computed on $1/\cos\theta$, is equal to
$(\sin^2\theta+\cos2\theta)/\cos^3\theta=1/\cos\theta$. This proves \eqref{eq:g2}.

Let us prove that $\varphi_2'\le0$ in $[0,\pi/2)$. We have
\[
 \varphi_2'(\theta)=\frac{\frac2\pi N(\theta)-\sin^3\theta}{\sin^2\theta\cos^2\theta},
 \qquad\text{where}\qquad N(\theta)=\sin\theta\cos\theta-\theta\cos2\theta .
\]
Hence it is enough to prove that the function
$\frac\pi2\sin^3\theta-N(\theta)$ is non-negative in $[0,\pi/2]$. It vanishes
at both endpoints and, since $N'(\theta)=4\theta\sin\theta\cos\theta$, its
derivative is
\[
 3\sin^2\theta\cos\theta\left(\frac\pi2-\frac{4\theta}{3\sin\theta}\right).
\]
The function $4\theta/(3\sin\theta)$ is increasing, from $4/3$ to $2\pi/3$, and
$4/3<\pi/2<2\pi/3$. Therefore the function is first increasing and then
decreasing, and the claim follows. Finally, $\tan\theta\,\varphi_2(\theta)$ is bounded
in $[0,\pi/2)$ by a constant $\kappa$: indeed, setting $\eta=\pi/2-\theta$, we have
\[
 \varphi_2(\theta)=\frac2\pi\left(1-\frac{2\eta}{\sin2\eta}\right)
 +\frac{1-\cos\eta}{\sin\eta\cos\eta}=O(\eta).
\]

By \eqref{eq:divgen} with $j=1$, \eqref{eq:g2} and \eqref{eq:cos}, we get
\[
 \diver\big(v\,\varphi_2(\theta)\nabla u\big)\le\sqrt{\Pg}-\frac4\pi\,v
 \qquad\text{in }\Om .
\]
On $\partial U_s$ we have $|v\,\varphi_2(\theta)\nabla u|\le\kappa s^2$. Integrating on
$U_s$, by the divergence theorem we obtain
\[
 \int_{U_s}\sqrt{\Pg}\dx\ge\frac4\pi\int_{U_s}v\dx-\kappa s^2P(\Om),
\]
and letting $s\to0^+$ we get \eqref{eq:int2}.
\end{proof}

\begin{proposition}\label{prop:two}
Let $\Om\in\K_n$ be such that $M(\Om)=u(0)=1/2$. Then,
\begin{equation}\label{eq:two}
 F(\Om)-f_n\ge
 \frac{2}{(n+2)|\Om|}\int_\Om\left(w-\sqrt{\Pg}\right)dx
 +\frac{8}{\pi(n+1)(n+2)|\Om|}\int_\Om\frac{w-\sqrt{\Pg}}{v}\dx .
\end{equation}
Moreover, $F(\Om)>f_n$ and $\Pol(\Om)>g_n$.
\end{proposition}
\begin{proof}
By \eqref{eq:pohozaev} and \eqref{eq:normal} we have
\[
 \int_\Om w\dx=(n+2)\int_\Om u\dx=\frac{n+2}2F(\Om)|\Om| .
\]
Hence, by \eqref{eq:int2} and \eqref{eq:int1},
\begin{align*}
 \frac{n+2}2F(\Om)|\Om|
 &=\int_\Om\left(w-\sqrt{\Pg}\right)dx+\int_\Om\sqrt{\Pg}\dx
 \ge\int_\Om\left(w-\sqrt{\Pg}\right)dx+\frac4\pi\int_\Om v\dx\\
 &\ge\int_\Om\left(w-\sqrt{\Pg}\right)dx
 +\frac4{\pi(n+1)}\int_\Om\frac{w-\sqrt{\Pg}}{v}\dx+\frac2{n+1}|\Om| ,
\end{align*}
which is \eqref{eq:two}. By \eqref{eq:wP} the two integrals are non-negative.
Assume by contradiction that $F(\Om)=f_n$. Then $w=\sqrt{\Pg}\le1$ in $\Om$.
On the other hand, since $\Delta(x\cdot\nabla u)=2\Delta u=-2$, the function $w$
is harmonic in $\Om$, and $w(0)=1$. By the strong maximum principle $w\equiv1$,
so that the first equality above gives $F(\Om)=2/(n+2)>f_n$, a contradiction.
Finally, $\Pol(\Om)>g_n$ follows from $F(\Om)>f_n$ and Lemma~\ref{lem:payne}.
\end{proof}

The two integrals in \eqref{eq:two} have different roles. In the next section
we estimate the second one from below by looking at a neighborhood of $\pOm$,
and the first one by looking at a neighborhood of the maximum point of $u$.

\section{Proof of Theorem \ref{thm:quant}}\label{sec:quant}

We keep the normalization \eqref{eq:normal}. In the first part of this section
we assume in addition that $\pOm$ is smooth, so that $u$ is smooth up to the
boundary and $\nabla u\ne0$ on $\pOm$. We remove this assumption at the end of
the proof.

\subsection{The estimate in terms of \texorpdfstring{$\gamma$}{gamma}}
Since $R_\Om\ge1$ by \eqref{eq:ball}, we have
\begin{equation}\label{eq:gammanorm}
 n|\Om|-P(\Om)\ge n|\Om|-P(\Om)R_\Om=\gamma(\Om)|\Om| .
\end{equation}
The difference on the left-hand side appears when we integrate
$(w-\sqrt{\Pg})/v$ on the level sets of $v$ close to $\pOm$. The error terms are
small where the graph of $v$ is steep, that is, where $|\nabla u|$ is not small.
We recall that, for $0<s<1$, the superlevel set $U_s=\{x\in\Om:\ v(x)>s\}$ is a
convex set with smooth boundary $\partial U_s=\{v=s\}$, and that
$(1-s)\Om\subseteq U_s\subseteq\Om$ by \eqref{eq:Us}. The next lemma states that
the part of $\partial U_s$ where $\Pg$ is small has small measure.

\begin{lemma}\label{lem:flow}
Let $\Om\in\K_n$ be such that $M(\Om)=u(0)=1/2$, and let $\pOm$ be smooth. For $0<s<1$
let $U_s=\{x\in\Om:\ v(x)>s\}$ be the superlevel set of $v$ defined in
Section~\ref{sec:prelim}. Then, for every $\ell>0$ we have
\[
 \Haus\big(\{x\in\partial U_s:\ \Pg(x)<\ell^2\}\big)\le n(n-1)\,\ell\,P(\Om).
\]
\end{lemma}
\begin{proof}
Let us first prove the estimate on $\pOm$, where $\Pg=|\nabla u|^2$. We can
assume that $\rho=n\ell<1$. Let $\Gamma_\rho$ be the set of the points of $\pOm$
which belong to the boundary of a ball of radius $\rho$ contained in $\Om$.
The torsion function of such a ball touches $u$ from below, so that
$|\nabla u|\ge\rho/n=\ell$ on $\Gamma_\rho$. The projection onto the convex set
$\overline{\Om_\rho}$ is $1$-Lipschitz and maps $\Gamma_\rho$ onto
$\partial\Om_\rho$. Hence $\Haus(\Gamma_\rho)\ge P(\Om_\rho)$ and, by
\eqref{eq:inner} and $R_\Om\ge1$,
\[
 \Haus\big(\{y\in\pOm:\ |\nabla u(y)|<\ell\}\big)\le P(\Om)-P(\Om_\rho)
 \le(n-1)\rho\,P(\Om).
\]
Let us now consider the flow of the vector field $\nabla u/|\nabla u|^2$, which
maps $\pOm$ onto $\partial U_s$. Along the flow $\Pg$ is non-decreasing, since
$\nabla\Pg\cdot\nabla u=2|\nabla u|^2(1+u_{\nu\nu})\ge0$ by \eqref{eq:unn}.
Moreover, the flow moves the level surfaces of $u$ in the direction of their
inner normal. Since they are boundaries of convex sets, it does not increase the
surface measure. This concludes the proof.
\end{proof}

\begin{lemma}\label{lem:Ig}
Let $\Om\in\K_n$ be such that $M(\Om)=u(0)=1/2$, and let $\pOm$ be smooth. Then,
\begin{equation}\label{eq:Ig}
 \frac1{|\Om|}\int_\Om\frac{w-\sqrt{\Pg}}{v}\dx\ge\frac{\gamma(\Om)^2}{2n(4n^2-n-2)}.
\end{equation}
\end{lemma}
\begin{proof}
Let $0<s<1$. On $\partial U_t$ we have $v=t$, $|\nabla v|=\tan\theta$ and
$x\cdot\nabla u=-t\tan\theta\,(x\cdot\nu)$, so that
\[
 \frac{w-\sqrt{\Pg}}{v|\nabla v|}
 =x\cdot\nu-\frac{1-t\cos\theta}{\sin\theta}
 \ge x\cdot\nu-1-\left(\frac1{\sin\theta}-1\right).
\]
Let us integrate on $\{v<s\}$ by means of the coarea formula. Since
$\int_{\partial U_t}x\cdot\nu\dH=n|U_t|$ and
$(1/\sin\theta-1)\tan\theta\le\cos\theta$, we get
\[
 \int_\Om\frac{w-\sqrt{\Pg}}{v}\dx\ge\int_0^s\big(n|U_t|-P(U_t)\big)\,dt
 -\int_{\{v<s\}}\cos\theta\dx .
\]
By \eqref{eq:Us} we have $P(U_t)\le P(\Om)$ and
$|U_t|\ge(1-t)^n|\Om|\ge(1-nt)|\Om|$. Hence
\begin{equation}\label{eq:first}
 \int_\Om\frac{w-\sqrt{\Pg}}{v}\dx\ge s\big(n|\Om|-P(\Om)\big)-\frac{n^2}2s^2|\Om|
 -\int_{\{v<s\}}\cos\theta\dx .
\end{equation}
Let us estimate the last integral. Since $v\Delta v=-1-|\nabla v|^2$ and the
level surfaces of $v$ are convex, a direct computation gives
\[
 -\diver\left(\frac{\nabla v}{\sqrt{1+|\nabla v|^2}}\right)\ge\frac{\cos\theta}{v}
 \qquad\text{in }\{v<1\}.
\]
The vector field on the left-hand side is $-\sin\theta\,\nu$. Integrating on
$\{t<v<s\}$ and letting $t\to0^+$, we obtain
\[
 \int_{\{v<s\}}\frac{\cos\theta}{v}\dx
 \le P(\Om)-P(U_s)+\int_{\partial U_s}(1-\sin\theta)\dH .
\]
By \eqref{eq:Us} we have $P(\Om)-P(U_s)\le(n-1)s\,P(\Om)$.
On $\partial U_s$ we have $1-\sin\theta\le\min\{1,\cos^2\theta\}=\min\{1,s^2/\Pg\}$.
Therefore, by Lemma~\ref{lem:flow},
\[
 \int_{\partial U_s}(1-\sin\theta)\dH
 \le\int_0^1\Haus\big(\{x\in\partial U_s:\ \Pg(x)<s^2/\xi\}\big)\,d\xi
 \le 2n(n-1)s\,P(\Om).
\]
Since $\cos\theta\le s\cos\theta/v$ in $\{v<s\}$ and $P(\Om)\le n|\Om|$ by
\eqref{eq:geometry}, we have proved that
\[
 \int_{\{v<s\}}\cos\theta\dx\le n(n-1)(2n+1)\,s^2|\Om| .
\]
Inserting this estimate in \eqref{eq:first} and using \eqref{eq:gammanorm}, we get
\[
 \frac1{|\Om|}\int_\Om\frac{w-\sqrt{\Pg}}{v}\dx\ge s\gamma(\Om)-\frac{n(4n^2-n-2)}2s^2 .
\]
If $\gamma(\Om)>0$, the choice $s=\gamma(\Om)/(n(4n^2-n-2))$ gives \eqref{eq:Ig}.
\end{proof}

\subsection{The estimate in terms of \texorpdfstring{$\alpha_2$}{alpha2}}
We now estimate the first integral in \eqref{eq:two}. Let us explain the idea.
In the proof of \eqref{eq:wP} we used \eqref{eq:lip} at the point
$y=-\nabla u(x)/\sqrt{\Pg(x)}$. If $\Om$ is the slab $\{|x_n|<1\}$, then
$\sqrt{1-2u(y)}=|y_n|$. Hence equality holds in \eqref{eq:lip} only in one
direction, while in the orthogonal ones $\sqrt{1-2u}$ does not increase at all, and one could move $y$ in these directions,
improving \eqref{eq:wP}. We show that every convex set behaves like the slab
in a neighborhood of the origin, where the role of the direction $e_n$ is
played by the direction in which $u$ is most concave.

More precisely, for a unit vector $\xi$ let $\mu_\xi=-u_{\xi\xi}(0)$. Since the
origin is a maximum point and $\Delta u=-1$, we have $\mu_\xi\ge0$, and the sum of
the $\mu_\xi$ over an orthonormal basis is one. We fix a unit vector $z$ such that
$\mu_z$ is the largest one, and we set
\[
 \delta=1-\mu_z,\qquad K=16(n+2),\qquad a=\frac1{4K}.
\]
Then $z$ is an eigenvector of $D^2u(0)$, and $\mu_\xi\le\delta$ for every $\xi$
orthogonal to $z$. The first step is to show that, in the ball $B_{2a}$, the
second derivatives of $u$ are close to their values at the origin, with an error
proportional to these values.

\begin{lemma}\label{lem:der}
For every unit vector $\xi$ and every $x\in B_{2a}$ we have
\begin{equation}\label{eq:der}
 |\nabla u_{\xi\xi}(x)|\le K\min\{\mu_\xi,1-\mu_\xi\}.
\end{equation}
\end{lemma}
\begin{proof}
The function $u_{\xi\xi}$ is harmonic, and its mean value on every ball centered
at the origin is $-\mu_\xi$. We first show that the mean value of $|u_{\xi\xi}|$
on $B_{1/4}$ is at most $2\mu_\xi$. By the concavity of $v$, the matrix
\[
 \frac{\nabla u\otimes\nabla u}{v^2}-D^2u=-v\,D^2v
\]
is positive semidefinite. In $B_{1/4}$ we have $v^2\ge15/16$ and
$|\nabla u|\le1/4$ by \eqref{eq:ball} and Lemma~\ref{lem:concave}, so that its
trace is at most $16/15$. Applying this matrix to $\xi$, we get the two
inequalities
\[
 u_{\xi\xi}\le\frac{16}{15}\,u_\xi^2,\qquad
 |\nabla u_\xi|^2\le4u_\xi^2-3u_{\xi\xi}\qquad\text{in }B_{1/4}.
\]
The function $u_\xi$ is harmonic and vanishes at the origin. Integrating along
the radii and using the subharmonicity of $|\nabla u_\xi|^2$, we see that the
mean value of $u_\xi^2$ on $B_{1/4}$ is at most $1/16$ of that of
$|\nabla u_\xi|^2$. By the second inequality, the mean value of $u_\xi^2$ is then
at most $\mu_\xi/4$, and by the first one the mean value of the positive part of
$u_{\xi\xi}$ is at most $\mu_\xi/2$. This proves the claim.

Let now $x\in B_{2a}$ and $b=1/4-1/(8(n+1))$, so that $B_b(x)\subset B_{1/4}$.
The gradient of a harmonic function $H$ satisfies
\[
 \nabla H(x)=\frac{n+2}{b^2}\,\frac1{|B_b|}\int_{B_b(x)}(y-x)H(y)\,dy .
\]
Applying this identity to $u_{\xi\xi}$, and observing that
$(4b)^{n+1}\ge1/2$, we get $|\nabla u_{\xi\xi}(x)|\le16(n+2)\mu_\xi$.
Finally, completing $\xi$ to an orthonormal basis and differentiating the
equation $\Delta u=-1$, the same bound holds with the sum of the remaining
$\mu$'s, which is $1-\mu_\xi$.
\end{proof}

The second step is the comparison with the slab.

\begin{lemma}\label{lem:local}
Let $y=tz+\eta$, with $\eta$ orthogonal to $z$ and $|y|\le2a$. Then,
\begin{equation}\label{eq:radial}
 \sqrt{1-2u(y)}\le\left(1-\frac\delta4\right)|y| .
\end{equation}
Moreover, if $|t|\le a$, then
\begin{equation}\label{eq:lateral}
 1-2u(y)\le t^2+7a^2\delta .
\end{equation}
\end{lemma}
\begin{proof}
Since $2aK=1/2$, by \eqref{eq:der} in $B_{2a}$ we have
\[
 -u_{\xi\xi}\le\mu_\xi+\frac{1-\mu_\xi}2\le1-\frac\delta2
 \qquad\text{and}\qquad
 -u_{\xi\xi}\le\frac32\mu_\xi .
\]
Since $\nabla u(0)=0$, integrating twice the first
inequality along the segment from $0$ to $y$ we get
$1-2u(y)\le(1-\delta/2)|y|^2$, which implies \eqref{eq:radial}.

Let us prove \eqref{eq:lateral}. We can assume $\eta\ne0$, and we set
$\tau=\eta/|\eta|$. Since $z$ is an eigenvector of $D^2u(0)$, the function
$t\mapsto u_\tau(tz)$ vanishes at $t=0$ together with its derivative, while its
second derivative is bounded by $K\delta$ by \eqref{eq:der}, applied with
$\xi=z$. Hence $|u_\tau(tz)|\le K\delta t^2/2$. Integrating twice
$-u_{\tau\tau}\le3\delta/2$ along the segment from $tz$ to $y$, we obtain
\[
 1-2u(y)\le1-2u(tz)+K\delta t^2|\eta|+\frac32\delta|\eta|^2\le t^2+7a^2\delta,
\]
where we used $1-2u(tz)\le t^2$, $|\eta|\le2a$ and $Ka=1/4$.
\end{proof}

Inequality \eqref{eq:lateral} says that, if $\delta$ is small, a point can be
moved in the directions orthogonal to $z$ almost without increasing $\sqrt{1-2u}$.
Inequality \eqref{eq:radial} is useful in the opposite case. We denote by
$\nabla_{z^\perp}u$ the projection of $\nabla u$ onto the hyperplane orthogonal
to $z$.

\begin{proposition}\label{prop:trans}
Let $\Om\in\K_n$ be such that $M(\Om)=u(0)=1/2$. Then,
\begin{equation}\label{eq:trans}
 \int_\Om\left(w-\sqrt{\Pg}\right)dx\ge\frac a{71}\int_\Om|\nabla_{z^\perp}u|\dx .
\end{equation}
\end{proposition}
\begin{proof}
Let $x\in\Om$ with $\nabla u(x)\ne0$. In what follows $v$, $\Pg$, $w$, $\nu$ and
$\nabla u$ are computed at $x$, and we set $\rho=|\nabla u|/\sqrt{\Pg}$, so that
$\rho\nu$ is the point chosen in the proof of \eqref{eq:wP}. Let us observe that
\begin{equation}\label{eq:move}
 \sqrt{1-2u(y)}\le\rho\qquad\Longrightarrow\qquad
 w-\sqrt{\Pg}\ge|\nabla u|\,\big(y\cdot\nu-\rho\big).
\end{equation}
Indeed, in this case $y\in\Om$ and $v(y)\ge\sqrt{1-\rho^2}=v/\sqrt{\Pg}$. Hence
\eqref{eq:support} gives $w\ge v^2/\sqrt{\Pg}+|\nabla u|\,y\cdot\nu$, and
$v^2/\sqrt{\Pg}=\sqrt{\Pg}-\rho|\nabla u|$.

\smallskip
\noindent\emph{Step 1.} We claim that
\begin{equation}\label{eq:absorb}
 \int_\Om\left(w-\sqrt{\Pg}\right)dx\ge\frac{a\delta}{10}\int_\Om\sqrt{\Pg}\dx .
\end{equation}
We move the point $\rho\nu$ along its radius. By \eqref{eq:radial} and the
Lipschitz continuity of $\sqrt{1-2u}$, for every $l\ge0$ we have
$\sqrt{1-2u(l\nu)}\le l-(\delta/4)\min\{l,2a\}$. If $l=(1+a\delta/2)\rho$, then
$\min\{l,2a\}\ge2a\rho$, so that $\sqrt{1-2u(l\nu)}\le\rho$. By \eqref{eq:move},
\[
 w-\sqrt{\Pg}\ge\frac{a\delta}2\,\rho\,|\nabla u|
 =\frac{a\delta}2\,\frac{|\nabla u|^2}{\sqrt{\Pg}}
 \ge\frac{a\delta}2\left(\sqrt{\Pg}-v\right).
\]
Integrating on $\Om$ and using \eqref{eq:int2} and $1-\pi/4>1/5$, we get
\eqref{eq:absorb}.

\smallskip
\noindent\emph{Step 2.} We claim that
\begin{equation}\label{eq:shift}
 w-\sqrt{\Pg}\ge a\,|\nabla_{z^\perp}u|-7a\delta\sqrt{\Pg} .
\end{equation}
We can assume that $7\delta<1$ and $\nabla_{z^\perp}u\ne0$, and we set
$\tau=-\nabla_{z^\perp}u/|\nabla_{z^\perp}u|$, so that
$-\tau\cdot\nabla u=|\nabla_{z^\perp}u|$. This time we move the point in the
direction $\tau$, which is orthogonal to $z$.

If $\rho\le a$, let $y=\rho\nu+a\tau$. Then $|y|\le2a$ and $|y\cdot z|\le\rho$,
so that $1-2u(y)\le\rho^2+7a^2\delta$ by \eqref{eq:lateral}. Hence
$v(y)\ge\sqrt{1-\rho^2}-7a^2\delta$, and \eqref{eq:support} gives
\[
 w\ge v\sqrt{1-\rho^2}+\rho|\nabla u|-a\,\tau\cdot\nabla u-7a^2\delta\,v
 =\sqrt{\Pg}+a\,|\nabla_{z^\perp}u|-7a^2\delta\,v,
\]
which implies \eqref{eq:shift}.

If $\rho>a$, let $y_0=a(1-7\delta)\nu+a\tau$. By \eqref{eq:lateral} we have
$1-2u(y_0)\le a^2(1-7\delta)^2+7a^2\delta\le a^2$. Hence the point
$y=y_0+(\rho-a)\nu$ satisfies $\sqrt{1-2u(y)}\le\rho$, by the Lipschitz continuity of
$\sqrt{1-2u}$. Since
$y\cdot\nu-\rho=a\,\tau\cdot\nu-7a\delta$ and
$|\nabla u|\,\tau\cdot\nu=|\nabla_{z^\perp}u|$, by \eqref{eq:move} we get
\[
 w-\sqrt{\Pg}\ge a\,|\nabla_{z^\perp}u|-7a\delta\,|\nabla u| ,
\]
which implies \eqref{eq:shift} also in this case.

\smallskip
\noindent\emph{Step 3.} Integrating \eqref{eq:shift} on $\Om$ and using
\eqref{eq:absorb}, we obtain
\[
 a\int_\Om|\nabla_{z^\perp}u|\dx\le\int_\Om\left(w-\sqrt{\Pg}\right)dx
 +7a\delta\int_\Om\sqrt{\Pg}\dx\le71\int_\Om\left(w-\sqrt{\Pg}\right)dx,
\]
which concludes the proof.
\end{proof}

\begin{proof}[Proof of Theorem~\ref{thm:quant}]
Let us prove inequality \eqref{eq:quant}.
Let $V$ be a plane such that $\diam(\pi_V\Om)=d_2(\Om)$. Since $V$ intersects
the hyperplane orthogonal to $z$, there exists a unit vector $\tau\in V$
orthogonal to $z$. The set $\Om$ lies between two hyperplanes orthogonal to
$\tau$ at distance at most $d_2(\Om)$. Let $b$ be such that
$|x\cdot\tau-b|\le d_2(\Om)/2$ in $\Om$. Integrating by parts, we get
\[
 \int_\Om u\dx=-\int_\Om(x\cdot\tau-b)\,u_\tau\dx
 \le\frac{d_2(\Om)}2\int_\Om|\nabla_{z^\perp}u|\dx .
\]
By \eqref{eq:normal}, the left-hand side is $F(\Om)|\Om|/2$. Therefore, if
$\pOm$ is smooth, \eqref{eq:two}, \eqref{eq:Ig} and \eqref{eq:trans} give
\[
 F(\Om)-f_n\ge A_n\gamma(\Om)^2+\frac{F(\Om)}{2272(n+2)^2}\,\frac1{d_2(\Om)} .
\]
If $\pOm$ is not smooth, we apply this inequality to the sets $U_s$, after a
dilation which restores \eqref{eq:normal}. By \eqref{eq:Us} and by the
monotonicity and the homogeneity of the quantities involved, we can let
$s\to0^+$. Removing the normalization, for every $\Om\in\K_n$ we have
\[
 F(\Om)-f_n\ge A_n\gamma(\Om)^2+\frac{F(\Om)}{2272(n+2)^2}\,\frac{\sqrt{2M(\Om)}}{d_2(\Om)} .
\]
Finally, the comparison with the torsion function of an inball and
\eqref{eq:geometry} give $\sqrt{2M(\Om)}\ge R_\Om/\sqrt n\ge w_\Om/((n+1)\sqrt n)$.
Since $F(\Om)>f_n$ and $\alpha_2\ge\alpha$, we get \eqref{eq:quant}. The
optimality of the exponents is proved in Section~\ref{sec:sharp}, see
Proposition~\ref{prop:optimal}.
\end{proof}

\section{Proof of Theorem \ref{thm:spectral}}\label{sec:spectral}

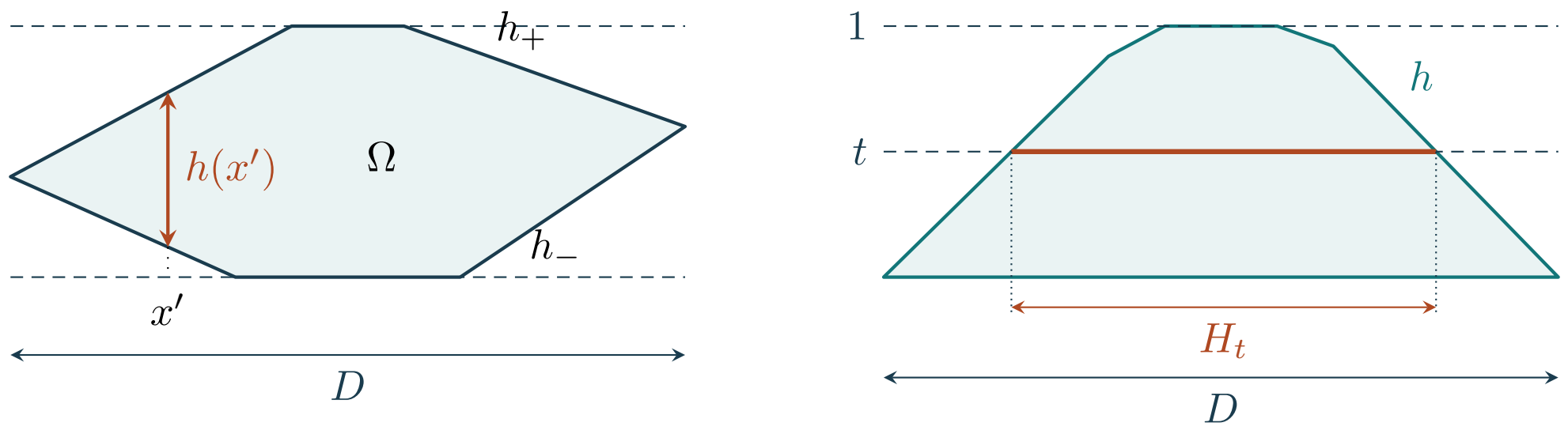
\begin{figure}[htbp]
\centering
\begin{tikzpicture}[x=.94cm,y=2.1cm,>=stealth,font=\small,line join=round]
\begin{scope}[xshift=-3.65cm]
 \filldraw[draw=ink,thick,fill=sea!9] (-3,.4)--(-1,0)--(1,0)--(3,.6)--(.5,1)--(-.5,1)--cycle;
 \draw[densely dashed,ink] (-3,0)--(3,0) (-3,1)--(3,1);
 \draw[<->,rust,thick] (-1.6,.12)--node[right] {$h(x')$} (-1.6,.736);
 \draw[dotted] (-1.6,.12)--(-1.6,0) node[below] {$x'$};
 \node[above] at (1.55,.84) {$h_+$};
 \node[below] at (1.85,.255) {$h_-$};
 \node at (.3,.48) {$\Omega$};
 \draw[<->,ink] (-3,-.31)--node[below] {$D$} (3,-.31);
\end{scope}
\begin{scope}[xshift=3.65cm]
 \filldraw[draw=sea,fill=sea!9,thick] (-3,0)--(-1,.88)--(-.5,1)--(.5,1)--(1,.92)--(3,0)--cycle;
 \draw[densely dashed,ink] (-3,1) node[left] {$1$} --(3,1);
 \draw[densely dashed,ink] (-3,.5) node[left] {$t$} --(3,.5);
 \draw[very thick,rust] (-1.864,.5)--(1.913,.5);
 \draw[densely dotted,ink] (-1.864,.5)--(-1.864,-.14) (1.913,.5)--(1.913,-.14);
 \draw[<->,rust] (-1.864,-.12)--node[below] {$H_t$} (1.913,-.12);
 \node[above right,sea] at (1.53,.68) {$h$};
 \draw[<->,ink] (-3,-.40)--node[below] {$D$} (3,-.40);
\end{scope}
\end{tikzpicture}
\caption{On the left, a section of $\Om$ parallel to $e$. On the right, the
graph of its length $h=h_+-h_-$ and the set $H_t$ where the sections are longer
than $t$.}
\label{fig:sections}
\end{figure}

In this section we change the normalization: we assume that $w_\Om=1$ and we fix
a direction $e$ of minimal width. Up to a rigid motion, $e=e_n$ and
\begin{equation}\label{eq:fibres}
 \Om=\{(x',t):\ x'\in D,\ h_-(x')<t<h_+(x')\},\qquad 0\le h_-<h_+\le1,
\end{equation}
where $D\subset\R^{n-1}$ is the projection of $\Om$, $h_-$ is convex and $h_+$ is
concave. The function
\[
 h=h_+-h_-
\]
is the length of the sections of $\Om$ parallel to $e$. It is concave, and its
maximum on $\overline D$ is $1$, attained at a point $x_0$, since $\overline\Om$
contains a segment of length $w_\Om$ parallel to $e$. For $0\le t<1$ we set
\[
 H_t=\{x'\in D:\ h(x')>t\},
\]
see Figure~\ref{fig:sections}. In what follows $c$ and $C$ denote positive
constants depending only on $n$, possibly different from line to line.

\subsection{Some geometric estimates}
Let $W$ and $r$ be the minimal width and the inradius of $D$. Since every plane
contains a direction orthogonal to $e$, and by \eqref{eq:geometry} in dimension
$n-1$, we have
\begin{equation}\label{eq:basewidth}
 1\le W\le d_2(\Om)\le\sqrt{1+W^2},\qquad r\ge\frac Wn,\qquad P(D)\le\frac{(n-1)|D|}{r}.
\end{equation}
Moreover, since $h$ is concave and $h\le1$,
\begin{equation}\label{eq:volume}
 \frac{|D|}n\le|\Om|=\int_D h\,dx'=\int_0^1|H_t|\,dt\le|D| .
\end{equation}
Let $B'_r(y')\subseteq D$ be an inball. Taking the convex combinations of the
segment of length $1$ over $x_0$ with the points of $\Om$ over this ball, for
every $0<s<1/2$ we see that $\Om$ contains a cylinder of radius $sr$ and height
$1-2s$. By the monotonicity of $\lambda_1$ and by separation of variables,
\[
 \lambda_1(\Om)\le\frac{\pi^2}{(1-2s)^2}+\frac{\lambda_1(B'_1)}{s^2r^2},
\]
where $B'_1$ is the unit ball of $\R^{n-1}$. Choosing $s=r^{-2/3}/4$ when $r\ge1$,
and using an inball of $\Om$ otherwise, by \eqref{eq:basewidth} we obtain
\begin{equation}\label{eq:lambda-upper}
 \pi^2\le\lambda_1(\Om)\le\pi^2+C\alpha_2(\Om)^{2/3},
\end{equation}
where the first inequality follows from the one-dimensional Poincar\'e
inequality on the sections.

The torsional rigidity of an interval of length $h$ is $h^3/12$. The next lemma
compares $T(\Om)$ with the integral of the torsional rigidities of the sections.

\begin{lemma}\label{lem:fibre}
Let $\Om\in\K_n$ with $w_\Om=1$. Then,
\begin{equation}\label{eq:fibre}
 0\le\frac1{12}\int_D h^3\,dx'-T(\Om)\le C\,\alpha_2(\Om)\,|\Om| .
\end{equation}
\end{lemma}
\begin{proof}
Dropping the derivatives with respect to $x'$ in \eqref{eq:var} and maximizing
on each section, we get the first inequality. Let us prove the second one. Let
$b(x')=\dist(x',\partial D)$, $\chi=\min\{1,b\}$ and
\[
 p(x',t)=\frac{(t-h_-(x'))(h_+(x')-t)}2 ,
\]
which on each section is the torsion function of the section. Since $0\le h_-<h_+\le1$,
at almost every point of $D$ we have $|\nabla h_-|,|\nabla h_+|\le1/b$. Hence
$|\nabla_{x'}(\chi p)|^2\le C\min\{1,b^{-2}\}$. Using $\chi p$ as a test function
in \eqref{eq:var}, we obtain
\[
 \frac1{12}\int_D h^3\,dx'-T(\Om)
 \le\frac1{12}\int_D(1-\chi)^2h^3\,dx'+\int_\Om|\nabla_{x'}(\chi p)|^2\dx
 \le C\int_D\min\{1,b^{-2}\}\,dx' .
\]
By the coarea formula and the monotonicity of the perimeter of the inner
parallel sets of $D$, the last integral is at most $2P(D)$. The conclusion
follows from \eqref{eq:basewidth} and \eqref{eq:volume}.
\end{proof}

On a thin cone the sets $H_t$ are homothetic to the base, with ratio $1-t$. The
next lemma states that in general they are larger, and that the difference is
controlled by the integrals of $h$ and $h^3$.

\begin{lemma}\label{lem:profile}
Let $\Om\in\K_n$ with $w_\Om=1$. Then,
\begin{equation}\label{eq:profile}
 \frac23\,\frac{\int_D h^3\,dx'}{\int_D h\,dx'}-f_n
 \ge\frac{c}{|\Om|}\left(|H_{1/2}|-\Big(\frac23\Big)^{n-1}|H_{1/4}|\right)\ge0 .
\end{equation}
\end{lemma}
\begin{proof}
By the concavity of $h$, for $0\le t<l<1$ the homothety of center $x_0$ and
ratio $(1-l)/(1-t)$ maps $H_t$ into $H_l$. Hence the function
$\beta(t)=|H_t|/(1-t)^{n-1}$ is non-decreasing, which gives the last inequality
in \eqref{eq:profile}. Let us consider on $(0,1)$ the probability measure
$d\mu=n(1-t)^{n-1}dt$. We have
\[
 \int_D h\,dx'=\frac1n\int_0^1\beta\,d\mu,\qquad
 \frac23\int_D h^3\,dx'=\frac2n\int_0^1t^2\beta\,d\mu,\qquad
 2\int_0^1t^2\,d\mu=f_n .
\]
Consequently,
\[
 n|\Om|\left(\frac23\,\frac{\int_D h^3\,dx'}{\int_D h\,dx'}-f_n\right)
 =\int_0^1\!\!\int_0^1(t^2-l^2)\big(\beta(t)-\beta(l)\big)\,d\mu(t)\,d\mu(l).
\]
The integrand is non-negative. Restricting the integral to $0<l<1/4$ and
$1/2<t<3/4$, where $\beta(t)-\beta(l)\ge\beta(1/2)-\beta(1/4)$, we get the
first inequality.
\end{proof}

Let $\tau$ be a direction of minimal width of $D$. We now estimate the width in
the direction $\tau$ of the region where the sections are long.

\begin{lemma}\label{lem:long}
Let $\Om\in\K_n$ with $w_\Om=1$, let $0<s\le1/4$, and let $l_s$ be the width of
the set $H_{1-s}$ in the direction $\tau$, that is, the length of its projection
onto a line parallel to $\tau$. Then,
\begin{equation}\label{eq:long}
 l_s\le
 C\,W\left(s+\frac23\,\frac{\int_D h^3\,dx'}{\int_D h\,dx'}-f_n\right).
\end{equation}
\end{lemma}
\begin{proof}
Let $S$ be a segment contained in $H_{1-s}$, let $|S|$ be its length and let $l$
be the length of its projection onto the direction $\tau$. Set
$\vartheta=1/(3-4s)\in[1/3,1/2]$. By the concavity of $h$,
\[
 (1-\vartheta)H_{1/4}+\vartheta S\subseteq H_{1/2} ,
\]
since $(1-\vartheta)/4+\vartheta(1-s)=1/2$. The set on the left-hand side is the
union of the translations of $(1-\vartheta)H_{1/4}$ along a segment of length
$\vartheta|S|$. If $A$ denotes the measure of the projection of $H_{1/4}$ in the
direction of $S$, with $A=1$ when $n=2$, we get
\[
 |H_{1/2}|\ge(1-\vartheta)^{n-1}|H_{1/4}|+\vartheta(1-\vartheta)^{n-2}|S|\,A .
\]
The chords of $D$ parallel to $S$ have length at most $W|S|/l$, since their
projection onto the direction $\tau$ has length at most $W$. Hence
$|H_{1/4}|\le A\,W|S|/l$. Since $(1-\vartheta)^{n-1}\ge(2/3)^{n-1}-Cs$, we obtain
\[
 c\,\frac lW\,|H_{1/4}|\le|H_{1/2}|-\Big(\frac23\Big)^{n-1}|H_{1/4}|+Cs\,|H_{1/4}| .
\]
Finally $|H_{1/4}|\ge(3/4)^{n-1}|D|\ge(3/4)^{n-1}|\Om|$ by \eqref{eq:volume}.
Dividing by $|H_{1/4}|$, taking the supremum over the segments $S$ and using
\eqref{eq:profile}, we get \eqref{eq:long}.
\end{proof}

\subsection{Conclusion of the proof}
\begin{proof}[Proof of Theorem~\ref{thm:spectral}]
Let us prove inequality \eqref{eq:spectral}.
By \eqref{eq:relation} and \eqref{eq:quant} we have
\begin{equation}\label{eq:start}
 \Pol(\Om)-g_n\ge c\left(\gamma(\Om)^2+\alpha_2(\Om)\right).
\end{equation}
Hence it is enough to prove that $\Pol(\Om)-g_n\ge c\,\alpha_2(\Om)^{2/3}$.
By \eqref{eq:fibre}, \eqref{eq:lambda-upper} and \eqref{eq:start},
\[
 8\big(\Pol(\Om)-g_n\big)=\lambda_1(\Om)\frac{8T(\Om)}{|\Om|}-\pi^2f_n
 \ge\lambda_1(\Om)\,\frac23\,\frac{\int_D h^3\,dx'}{\int_D h\,dx'}-\pi^2f_n
 -C\big(\Pol(\Om)-g_n\big).
\]
Since the quotient is at least $f_n$ by \eqref{eq:profile}, we get
\begin{equation}\label{eq:both}
 \big(\lambda_1(\Om)-\pi^2\big)
 +\left(\frac23\,\frac{\int_D h^3\,dx'}{\int_D h\,dx'}-f_n\right)
 \le C\big(\Pol(\Om)-g_n\big),
\end{equation}
where both terms on the left-hand side are non-negative.

Let $\psi$ be a first eigenfunction of $\Om$ with $\int_\Om\psi^2\dx=1$, extended
by zero. By the Poincar\'e inequality on the sections,
\begin{equation}\label{eq:energy}
 \lambda_1(\Om)-\pi^2\ge\int_{\Rn}|\partial_\tau\psi|^2\dx
 +\pi^2\int_\Om\left(\frac1{h^2}-1\right)\psi^2\dx .
\end{equation}
Let $s=(\lambda_1(\Om)-\pi^2)/\pi^2$. If $s>1/4$, the claim follows from
\eqref{eq:both}, so that we can assume $s\le1/4$. Where $h\le1-s$ we have
$h^{-2}-1\ge2s$. Hence, by \eqref{eq:energy}, the integral of $\psi^2$ over the
sections whose length is at most $1-s$ is not larger than $1/2$, and
\begin{equation}\label{eq:half}
 \int_{H_{1-s}\times\R}\psi^2\dx\ge\frac12 .
\end{equation}
On the other hand, integrating the derivative of $\psi^2$ on the lines parallel
to $\tau$, for every interval $I$ of length $l$ we have
\[
 \int_{\{x\cdot\tau\in I\}}\psi^2\dx
 \le2l\int_{\Rn}|\psi|\,|\partial_\tau\psi|\dx
 \le2l\left(\lambda_1(\Om)-\pi^2\right)^{1/2} .
\]
Let us apply this inequality to the projection of $H_{1-s}$ onto the direction
$\tau$. By \eqref{eq:half}, \eqref{eq:long} and \eqref{eq:both} we obtain
\[
 \frac12\le C\,W\big(\Pol(\Om)-g_n\big)\left(\lambda_1(\Om)-\pi^2\right)^{1/2}
 \le C\,W\big(\Pol(\Om)-g_n\big)^{3/2}.
\]
Since $W\le d_2(\Om)=1/\alpha_2(\Om)$, this proves \eqref{eq:spectral}. The
optimality of the exponents is proved in Section~\ref{sec:sharp}, see
Proposition~\ref{prop:optimal}.
\end{proof}

\section{Optimality of the exponents}\label{sec:sharp}

\begin{figure}[htbp]
\centering
\begin{tikzpicture}[x=1cm,y=1cm,>=stealth,font=\small,line join=round]
\begin{scope}[shift={(-3.55,0)}]
 \filldraw[draw=ink,thick,fill=sea!9] (-2.45,0)--(2.45,0)--(0,1.8)--cycle;
 \draw[densely dashed,ink] (0,0)--(0,1.8);
 \draw[<->,ink] (-2.62,0)--node[left] {$\varepsilon$} (-2.62,1.8);
 \draw[densely dotted,ink] (-2.62,1.8)--(0,1.8);
 \draw[<->,ink] (-2.45,-.22)--node[below] {$2$} (2.45,-.22);
 \node[above,ink] at (0,1.94) {$C_\varepsilon$};
\end{scope}
\begin{scope}[shift={(3.05,0)}]
 \filldraw[draw=ink,fill=rust!17,thick] (-2.45,0)--(2.45,0)--(2.45,.62)--(0,1.8)--(-2.45,.62)--cycle;
 \filldraw[draw=sea,fill=sea!10,dashed,thick] (-2.45,0)--(0,1.8)--(2.45,0)--cycle;
 \draw[densely dotted,ink] (-2.45,.62)--(2.74,.62);
 \draw[<->,ink] (2.66,0)--node[right] {$a\varepsilon$} (2.66,.62);
 \draw[<->,ink] (-2.45,-.22)--node[below] {$2$} (2.45,-.22);
 \node[above,ink] at (0,1.94) {$\Omega_{\varepsilon,a}$};
\end{scope}
\end{tikzpicture}
\caption{Axial sections of the cone $C_\eps$ and of the set $\Om_{\eps,a}$,
which contains $C_\eps$ (dashed).}
\label{fig:sharp}
\end{figure}
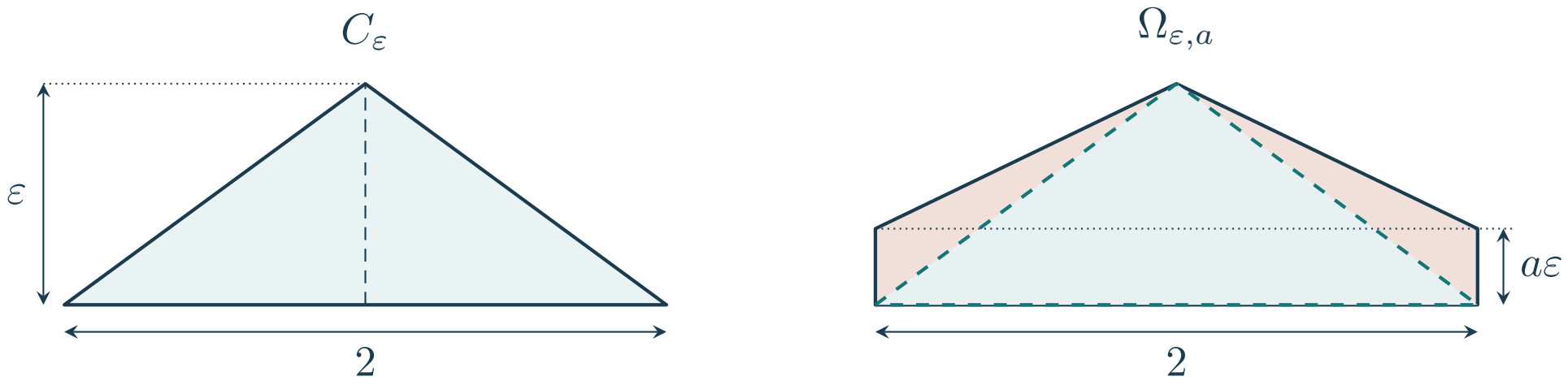

In this section we complete the proofs of Theorems~\ref{thm:quant} and
\ref{thm:spectral}, by considering the two families of convex sets in
Figure~\ref{fig:sharp}. Let $B'$ be the unit ball of $\R^{n-1}$. For $0<\eps<1$
and $0\le a<1$ we set
\[
 \Om_{\eps,a}=\{(x',x_n):\ x'\in B',\ 0<x_n<\eps\,h_a(x')\},\qquad
 h_a(x')=1-(1-a)|x'| .
\]
For $a=0$ we obtain the cones $C_\eps=\Om_{\eps,0}$, while for $a>0$ the set
$\Om_{\eps,a}$ is a cone on top of a cylinder of height $a\eps$. We have
$C_\eps\subseteq\Om_{\eps,a}\subseteq B'\times(0,\eps)$. Hence the minimal width
of $\Om_{\eps,a}$ is $\eps$, while its diameter and $d_2(\Om_{\eps,a})$ are
between $2$ and $3$, since every plane contains a direction parallel to the base.

\begin{proposition}\label{prop:sharp}
Let $n\ge2$ and $0\le a<1$. Then, for $\eps$ small enough,
\begin{equation}\label{eq:sharpF}
 F(\Om_{\eps,a})\le\big(1+C\eps\big)\,\frac23\,
 \frac{\int_{B'}h_a^3\,dx'}{\int_{B'}h_a\,dx'},\qquad
 \Pol(\Om_{\eps,a})\le\big(1+C\eps^{2/3}\big)\,\frac{\pi^2}{12}\,
 \frac{\int_{B'}h_a^3\,dx'}{\int_{B'}h_a\,dx'} .
\end{equation}
Moreover,
\begin{equation}\label{eq:moments}
 \frac23\,\frac{\int_{B'}h_a^3\,dx'}{\int_{B'}h_a\,dx'}
 =f_n\left(1+\frac{n(n-1)\,a^2\,(3+(n+1)a)}{6\,(1+(n-1)a)}\right),
 \qquad
 \lim_{\eps\to0^+}\gamma(\Om_{\eps,a})=\frac{n(n-1)\,a}{1+(n-1)a} .
\end{equation}
\end{proposition}
\begin{proof}
As in the proof of Lemma~\ref{lem:fibre}, we have
\[
 T(\Om_{\eps,a})\le\frac{\eps^3}{12}\int_{B'}h_a^3\,dx',\qquad
 |\Om_{\eps,a}|=\eps\int_{B'}h_a\,dx' .
\]
Let us estimate the maximum of the torsion function from below. Since
$C_\eps\subseteq\Om_{\eps,a}$, it is enough to consider the cone. Let
$U(x',t)=\eps^{-2}u_{C_\eps}(x',\eps t)$, which satisfies
$-\eps^2\Delta_{x'}U-U_{tt}=1$ in $C_1$. For $b>0$ the polynomial
\[
 Z(x',t)=\frac t2\left(1-t-\frac1{4b}-b|x'|^2-\frac{(n-1)\,b\,\eps^2}3\,(1-t^2)\right)
\]
satisfies the same equation. It vanishes for $t=0$, and it is non-positive on
the rest of the boundary of $C_1$, where $1-t=|x'|\le1/(4b)+b|x'|^2$. By the
comparison principle $U\ge Z$. Choosing $b=1/(\eps\sqrt{n-1})$ and evaluating at
the point $(0,1/2)$, we obtain
\[
 M(\Om_{\eps,a})\ge M(C_\eps)\ge\frac{\eps^2}8\left(1-\sqrt{n-1}\;\eps\right),
\]
which gives the first inequality in \eqref{eq:sharpF}. As for the second one,
by the monotonicity of $\lambda_1$ and by \eqref{eq:lambda-upper}, which is
invariant by dilations, we have
$\eps^2\lambda_1(\Om_{\eps,a})\le\eps^2\lambda_1(C_\eps)\le\pi^2+C\eps^{2/3}$.

The first equality in \eqref{eq:moments} follows by expanding the cube and
integrating the powers of $|x'|$ in polar coordinates. Finally, as $\eps\to0^+$
the inradius of $\Om_{\eps,a}$ is asymptotic to $\eps/2$ and its perimeter tends
to $2|B'|$, while $|\Om_{\eps,a}|=\eps|B'|(1+(n-1)a)/n$. This gives the limit of
$\gamma$.
\end{proof}

\begin{proposition}\label{prop:optimal}
The exponents in \eqref{eq:quant} and in \eqref{eq:spectral} are optimal.
\end{proposition}
\begin{proof}
Let us start with $\alpha_2$ and $\alpha$. For $a=0$ the right-hand side of
\eqref{eq:moments} is $f_n$, so that by \eqref{eq:sharpF}
\[
 F(C_\eps)-f_n\le C\eps,\qquad\Pol(C_\eps)-g_n\le C\eps^{2/3},
\]
while $\alpha_2(C_\eps)=\alpha(C_\eps)=\eps/2$. Hence the exponent $1$ in
\eqref{eq:quant} and the exponent $2/3$ in \eqref{eq:spectral} cannot be
decreased.

Let us now consider $\gamma$. Assume that for some $q\in(0,2)$ and some $c>0$ the
inequality $F(\Om)-f_n\ge c\,\gamma(\Om)^q$ holds for every $\Om\in\K_n$. Applying
it to $\Om_{\eps,a}$ and letting $\eps\to0^+$, by Proposition~\ref{prop:sharp} we
get
\[
 c\left(\frac{n(n-1)\,a}{1+(n-1)a}\right)^q
 \le f_n\,\frac{n(n-1)\,a^2\,(3+(n+1)a)}{6\,(1+(n-1)a)}
\]
for every $a\in(0,1)$, which is false for $a$ small. The same argument applies to
$\Pol$.
\end{proof}

\begin{remark}\label{rem:example}
In dimension $n\ge3$ the estimates in terms of $\alpha_2$ give more information
than those in terms of $\alpha$. For instance, let $\Om_L$ be the simplex with
vertices $0,e_1,\ldots,e_{n-1},Le_n$, with $L\ge1$. Every simplex is a
tangential body, and $\alpha(\Om_L)\le1/L$. On the other hand, $\Om_L$ contains
$\Om_1$, and its projection onto the plane spanned by $e_1$ and $e_2$ does not
depend on $L$. Hence $\alpha_2(\Om_L)$ is bounded away from zero, and by
Theorems~\ref{thm:quant} and \ref{thm:spectral} the same holds for $F-f_n$ and
$\Pol-g_n$.
\end{remark}

\section*{Acknowledgments}

The authors were partially supported by Gruppo Nazionale per l’Analisi Matematica, la Probabilità e le loro Applicazioni
(GNAMPA) of Istituto Nazionale di Alta Matematica (INdAM). R. Sannipoli was supported by the grant no. 26-21940S
of the Czech Science Foundation.

\section*{Declaration on the use of artificial intelligence}
The results of this paper were obtained by the authors with the support of
MoS-Board, a blackboard of AI agents based on large language models by Anthropic
and OpenAI. It was used to explore the problem, to develop and check the
arguments, and to draft the manuscript.

\noindent The authors take full responsibility for the content of this paper.

\end{document}